\documentclass[12pt,a4paper]{article}

\usepackage[T1]{fontenc}
\usepackage{lmodern}
\usepackage{microtype}
\usepackage{geometry}
\usepackage{amsmath,amssymb,amsthm,mathtools}
\usepackage{enumitem}
\usepackage[hidelinks]{hyperref}
\hypersetup{
 pdftitle={Sharp bounds for the harmonic mean of low Gaussian Neumann eigenvalues without symmetry},
 pdfauthor={Francesco Chiacchio},
 pdfkeywords={Neumann eigenvalues, Ornstein-Uhlenbeck operator, Gauss space, Szego-Weinberger inequality, Weinberger centre, Gaussian contraction, harmonic mean, quantitative stability}
}

\numberwithin{equation}{section}
\newtheorem{theorem}{Theorem}[section]
\newtheorem{proposition}[theorem]{Proposition}
\newtheorem{lemma}[theorem]{Lemma}
\newtheorem{corollary}[theorem]{Corollary}
\theoremstyle{definition}
\newtheorem{definition}[theorem]{Definition}
\theoremstyle{remark}
\newtheorem{remark}[theorem]{Remark}

\newcommand{\R}{\mathbb R}
\newcommand{\Sph}{\mathbb S}
\newcommand{\dd}{\,\mathrm d}
\newcommand{\cA}{\mathcal A}
\newcommand{\cE}{\mathcal E}
\newcommand{\cH}{\mathcal H}
\newcommand{\D}{\mathcal D}
\DeclareMathOperator{\tr}{tr}

\title{\bfseries Sharp bounds for the harmonic mean of low Gaussian Neumann eigenvalues without symmetry}
\author{Francesco Chiacchio\thanks{Dipartimento di Matematica e Applicazioni
``R.~Caccioppoli'', Universit\`a degli Studi di Napoli Federico~II,
Complesso Universitario di Monte Sant'Angelo, Via Cintia, 80126 Napoli,
Italy. E-mail: \texttt{francesco.chiacchio@unina.it}}}
\date{}

\begin{document}
\maketitle

\begin{abstract}
Let $\Omega\subset\R^N$, $N\ge2$, be a connected Lipschitz domain with compact Gaussian Sobolev
embedding, and let $B_R$ be the ball centred at the origin with the same Gaussian measure. We prove
that $B_R$ maximises the harmonic mean of the first $N$ positive Neumann eigenvalues of the
Ornstein--Uhlenbeck operator, with equality only for $B_R$. No symmetry or centring
assumption is made on $\Omega$: to our knowledge, this is the first sharp inequality of
Szeg\H{o}--Weinberger type for a weighted measure that holds for every domain. A one-dimensional Gaussian quantile map
centres the trial functions and contracts their energy. After reflection averaging, the image
measure is dominated by the standard Gaussian, which permits a comparison of the mass and energy
matrices. We prove sharp quadratic stability in the Gaussian measure of the symmetric difference
from $B_R$ for the harmonic mean, the sum of the reciprocals, and the first positive eigenvalue.
For the harmonic mean, two energy remainders control the exterior mass and the displacement of
the centring parameter. Translated balls with a mass-preserving radius correction establish
optimality of the exponent. We also obtain a separate deficit bound for the Weinberger centre.
\end{abstract}

\medskip
\noindent\textbf{2020 Mathematics Subject Classification.} Primary 35P15;
Secondary 35J25, 49R05, 60E15.

\noindent\textbf{Keywords.} Neumann eigenvalues, Ornstein--Uhlenbeck
operator, Gauss space, Szeg\H{o}--Weinberger inequality, Weinberger
centre, harmonic mean, Gaussian contraction, quantitative stability.

\section{Introduction and main results}\label{sec:intro}

Let $N\ge2$ and let
\[
 \dd\gamma(x)=(2\pi)^{-N/2}e^{-|x|^2/2}\dd x
\]
be the standard Gaussian measure on $\R^N$. For a domain
$\Omega\subset\R^N$ we consider the Neumann eigenvalue problem for the
Ornstein--Uhlenbeck operator,
\begin{equation}\label{eq:problem}
 -\Delta u+x\cdot\nabla u=\mu u\quad\text{in }\Omega,
 \qquad
 \frac{\partial u}{\partial\nu}=0\quad\text{on }\partial\Omega ,
\end{equation}
that is, $-\operatorname{div}(e^{-|x|^2/2}\nabla u)=\mu e^{-|x|^2/2}u$ with
the natural boundary condition. We denote by $\cA_N$ the class of connected Lipschitz
domains $\Omega\subset\R^N$ with $0<\gamma(\Omega)<1$ for which the
embedding of the weighted Sobolev space $H^1(\Omega,\gamma)$ into
$L^2(\Omega,\gamma)$ is compact. Every bounded connected Lipschitz domain belongs
to $\cA_N$, and so do many unbounded ones, see \cite{ChiacchioDiBlasio,ChiacchioGavitone} and
Remark~\ref{rem:examples}. For $\Omega\in\cA_N$ the spectrum of
\eqref{eq:problem}, counted with multiplicity, is a sequence
\[
 0=\mu_0(\Omega)<\mu_1(\Omega)\le\mu_2(\Omega)\le\cdots\to\infty .
\]
Throughout the paper $B_R$ denotes the ball of radius $R$ centred at the
origin and $B_R(x_0)$ the ball of radius $R$ centred at $x_0$.

The classical Szeg\H{o}--Weinberger inequality \cite{Szego,Weinberger}
states that, among Euclidean domains of given volume, the ball maximises
the first nonzero eigenvalue of the Neumann Laplacian. Its Gaussian
counterpart was proved in \cite{ChiacchioDiBlasio} for domains that are
symmetric with respect to the origin: if $\Omega=-\Omega$ and
$\gamma(B_R)=\gamma(\Omega)$, then $\mu_1(\Omega)\le\mu_1(B_R)$. Under the same symmetry assumption, Gao and Wang \cite{GaoWang} obtained the Gaussian harmonic-mean inequality for the first $N-1$ positive eigenvalues, and \cite{ChiacchioNeumann} established the comparison for all $N$. Wang, Sun and Zhu \cite{SunWangZhu} proved a corresponding result for radial log-concave measures. For the Euclidean Neumann Laplacian, the corresponding inequality was conjectured by Ashbaugh and Benguria \cite{AB1993N}; Xia and Wang \cite{XiaWang} proved it for the first $N-1$ positive eigenvalues, and the full reciprocal-sum inequality was proved by He, Li and Tang \cite{HLT}.

Weinberger's proof uses the trial functions
$G(|x|)x_i/|x|$, where $G$ is the radial profile of the first
eigenfunctions of $B_R$ extended by a constant, and it requires them to be
orthogonal to the constants in $L^2(\Omega,\gamma)$. For symmetric
domains this is automatic, because the trial functions are odd. In the
Euclidean case orthogonality is obtained for every domain by translating
the trial functions to a suitable centre $x_0$; in Gauss space, however,
the measure is not translation invariant, and a translated centre
destroys the radial structure of the weight, see the discussion in
\cite{ChiacchioNeumann}. We treat arbitrary domains in $\cA_N$.

Owing to this obstruction, in the weighted setting the symmetry of the domain has so far been a
standing assumption. It is required in \cite{ChiacchioDiBlasio} for the first eigenvalue in Gauss
space, in \cite{GaoWang} and
\cite{ChiacchioNeumann} for the Gaussian harmonic mean, in \cite{SunWangZhu} for radial
log-concave measures in space forms, and in \cite{GaoWangZhu} for the second Robin eigenvalue of
a weighted Laplacian. For the Witten Laplacian with measure $e^{-\psi(|x|)}\dd x$, the
Szeg\H{o}--Weinberger type inequalities of Chen and Mao \cite{ChenMaoJST} also require the domain
to be centrally symmetric about the centre of the weight (see the corrigendum appended to the
arXiv version), while in \cite{ChenMaoAB} the weight is radial about a point adapted to the
domain and $\psi$ is non-increasing and convex, which excludes the Gaussian weight.

To the best of our knowledge, the results of this paper are the first sharp inequalities of
Szeg\H{o}--Weinberger type for a weighted measure which hold for every domain, with no symmetry
and no centring condition. They are obtained for the first eigenvalue and for the harmonic mean of
the first $N$ eigenvalues, in both cases with the characterisation of equality and with a
quantitative form whose exponent is optimal.

The starting point of this paper is that Weinberger's argument does not
need the weight to be radial around $x_0$. It only needs a one-sided
comparison between the Gaussian measure of the balls centred at $x_0$ and
that of the balls centred at the origin, and this is exactly Anderson's
inequality \cite{Anderson}:
\[
 \gamma\bigl(B_\rho(x_0)\bigr)\le\gamma\bigl(B_\rho\bigr)
 \qquad\text{for all }\rho>0,\ x_0\in\R^N .
\]
The centre $x_0$ is provided by the energy-minimisation argument of
Laugesen \cite{Laugesen}. Our first result is the following.

\begin{theorem}\label{thm:main}
Let $N\ge2$, let $\Omega\in\cA_N$ and let $R>0$ be such that
$\gamma(B_R)=\gamma(\Omega)$. Then
\begin{equation}\label{eq:SW}
 \mu_1(\Omega)\le\mu_1(B_R).
\end{equation}
Equality holds if and only if $\Omega=B_R$.
\end{theorem}

The proof gives more. Let $g$ be the radial profile of the first
eigenfunctions of $B_R$ (Lemma~\ref{lem:ball}) and let $G$ be its
extension by the constant $g(R)$. In Section~\ref{sec:tools} we show that
for every measurable $\Omega$ with $\gamma(\Omega)>0$ there is a unique
point $x_0=x_0(\Omega)$, which we call the \emph{Weinberger centre} of
$\Omega$, such that
\[
 \int_\Omega G(|x-x_0|)\,\frac{x-x_0}{|x-x_0|}\dd\gamma(x)=0 ,
\]
and that $x_0=0$ when $\Omega=-\Omega$. The deficit in \eqref{eq:SW} is
controlled from below by the distance of $x_0$ from the origin.

\begin{theorem}\label{thm:quant}
Under the assumptions of Theorem~\ref{thm:main}, let $x_0$ be the
Weinberger centre of $\Omega$. Then
\begin{equation}\label{eq:quant}
 \mu_1(\Omega)\ \le\ \mu_1(B_R)\,
 \biggl(1-\frac{\cE_{N,R}(|x_0|)}{g(R)^2\,\gamma(\Omega)}\biggr),
\end{equation}
where $\cE_{N,R}\colon[0,\infty)\to[0,\infty)$ is the function defined in
\eqref{eq:Edef}. It depends only on $N$ and $R$, it is strictly
increasing, $\cE_{N,R}(0)=0$, and
\begin{equation}\label{eq:Eexp}
 \cE_{N,R}(a)=\frac{a^2}{N}\int_{B_R}g(|x|)^2\dd\gamma+O(a^4)
 \qquad\text{as }a\to0 .
\end{equation}
\end{theorem}

The deficit in \eqref{eq:SW} also controls how far $\Omega$ is from the
centred ball. Write $m=\gamma(B_R)$ and
$\alpha_\gamma(\Omega)=\gamma(\Omega\triangle B_R)/m$; the reference ball
is fixed at the origin, and no minimisation over translations is made. In
the Euclidean setting a quantitative Szeg\H{o}--Weinberger inequality,
with the sharp exponent, was obtained by Brasco and Pratelli
\cite{BrascoPratelli}.

\begin{theorem}
\label{thm:stability}
For every $N\ge2$ and $R>0$ there is $C_{N,R}>0$ such that every
$\Omega\in\cA_N$ with $\gamma(\Omega)=\gamma(B_R)$ satisfies
\begin{equation}\label{eq:stability}
 \mu_1(B_R)-\mu_1(\Omega)
 \ge C_{N,R}\,\alpha_\gamma(\Omega)^2.
\end{equation}
An admissible value of $C_{N,R}$ is given in \eqref{eq:Cstable}.
For each fixed $N$ and $R$, no power $p<2$ can replace $2$ with a positive constant valid for all such domains.
\end{theorem}

Sharpness already holds among balls. A small translation changes their Gaussian asymmetry to first
order. After the radius is adjusted to preserve mass, the first variation vanishes on the entire
first positive eigenspace. The spectral deficit is therefore of order two. The best value of the
stability constant is undetermined.

The comparison for the harmonic mean involves all $N$ trial functions. Translation to the Weinberger
centre gives the scalar estimates for \eqref{eq:SW}, while the reciprocal sum requires simultaneous
control of the mass and energy matrices.

\begin{theorem}[Harmonic mean]\label{th:hm}
Let $N\ge2$ and let $\Omega\in\cA_N$ have the same Gaussian measure as $B_R$. Then
\begin{equation}\label{eq:hm}
 \sum_{j=1}^N\frac{1}{\mu_j(\Omega)}\ge\frac{N}{\mu_1(B_R)}.
\end{equation}
Equality holds if and only if $\Omega=B_R$.
\end{theorem}

Equivalently, $N/(\sum_{j=1}^N\mu_j(\Omega)^{-1})\le\mu_1(B_R)$. The right-hand side is the harmonic
mean on the ball because its first positive eigenvalue has multiplicity $N$. For the proof we
construct a Gaussian contraction $T_z$ with a parameter $z$ chosen to make all trial functions
mean-zero. The even part of the image of $\mathbf1_\Omega\gamma$ under $T_z$ is dominated by
$\gamma$. This domination suffices for the required matrix comparisons. The proof uses existence of
$z$ alone. The point $x_0$ in the quantitative estimates is the uniquely determined Weinberger
centre from \eqref{eq:centre}.

Since $\mu_1(\Omega)\le\mu_j(\Omega)$ for every $j\ge1$, Theorem~\ref{th:hm} contains
Theorem~\ref{thm:main}, including its equality case: if $\mu_1(\Omega)=\mu_1(B_R)$, then the
left-hand side of \eqref{eq:hm} is at most $N/\mu_1(B_R)$, so equality holds in \eqref{eq:hm}. We
nevertheless give the direct proof of Theorem~\ref{thm:main} by Anderson's inequality in
Section~\ref{sec:first}, because Theorems~\ref{thm:quant} and~\ref{thm:stability}, which involve
the Weinberger centre $x_0$, are obtained from it.

\begin{theorem}[Sharp stability of the harmonic mean]\label{th:hmstability}
Under the assumptions of Theorem~\ref{th:hm}, let
$H_N(\Omega)=N/(\sum_{j=1}^N\mu_j(\Omega)^{-1})$ and $\lambda=\mu_1(B_R)$.
There are positive constants $C^{\rm hm}_{N,R}$ and $C_{\rm rec}$, depending only on $N,R$,
such that
\begin{align}
 \lambda-H_N(\Omega)&\ge C^{\rm hm}_{N,R}\,\alpha_\gamma(\Omega)^2,\label{eq:hmstability}\\
 \sum_{j=1}^N\frac1{\mu_j(\Omega)}-\frac N\lambda
 &\ge C_{\rm rec}\,\alpha_\gamma(\Omega)^2.\label{eq:recstabintro}
\end{align}
In both inequalities the exponent two is optimal, even among balls of fixed Gaussian measure.
\end{theorem}

Sections~\ref{sec:prelim} and~\ref{sec:tools} give the ball eigenfunctions and the comparison for
translated balls. Section~\ref{sec:first} proves the first-eigenvalue bounds, including the
optimality of the stability exponent. Section~\ref{sec:harmonic} proves Theorem~\ref{th:hm}.
Section~\ref{sec:hmstability} proves Theorem~\ref{th:hmstability} by quantifying the loss in the energy matrix.

\section{Preliminaries}\label{sec:prelim}

\subsection{Variational setting}

For $\Omega\in\cA_N$, $H^1(\Omega,\gamma)$ is the space of functions
$u\in W^{1,1}_{\mathrm{loc}}(\Omega)$ with $u,|\nabla u|\in
L^2(\Omega,\gamma)$. A number $\mu$ is an eigenvalue of
\eqref{eq:problem} if there is $u\in H^1(\Omega,\gamma)\setminus\{0\}$
such that
\[
 \int_\Omega\nabla u\cdot\nabla v\dd\gamma=\mu\int_\Omega uv\dd\gamma
 \qquad\text{for all }v\in H^1(\Omega,\gamma).
\]
Since $\Omega$ is connected, $\mu_0(\Omega)=0$ is simple with constant
eigenfunctions, and
\begin{equation}\label{eq:minmax}
 \mu_1(\Omega)=\min\biggl\{
 \frac{\int_\Omega|\nabla u|^2\dd\gamma}{\int_\Omega u^2\dd\gamma}\;:\;
 u\in H^1(\Omega,\gamma)\setminus\{0\},\ \int_\Omega u\dd\gamma=0\biggr\}.
\end{equation}

\begin{remark}[Domains in $\cA_N$]\label{rem:examples}
The class $\cA_N$ contains the class of domains introduced in
\cite[Definition~2.2]{ChiacchioGavitone}, whose definition requires, in addition, the compactness
of the trace operator from $H^1(\Omega,\gamma)$ into $L^2(\partial\Omega,\gamma)$. Hence, by
\cite[Remark~2.3]{ChiacchioGavitone} and the references given there, the following connected
domains belong to $\cA_N$:
\begin{enumerate}[label=\textup{(\alph*)},leftmargin=2.4em]
\item bounded Lipschitz domains;
\item half-spaces and open slabs $\{x\in\R^N:s<x\cdot e<t\}$, with $e\in\Sph^{N-1}$ and $s<t$;
\item domains $\Omega\ne\R^N$ with compact Lipschitz boundary, for instance the complement of a
closed ball or, more generally, of a compact convex body with nonempty interior;
\item domains of class $C^2$ which satisfy a uniform interior and exterior ball condition and
$\inf_{\partial\Omega}x\cdot\nu>-\infty$, where $\nu$ is the outer unit normal.
\end{enumerate}
More generally, a connected Lipschitz domain $\Omega$ with $0<\gamma(\Omega)<1$ belongs to
$\cA_N$ whenever there is a bounded extension operator from $H^1(\Omega,\gamma)$ to
$H^1(\R^N,\gamma)$, because the embedding of $H^1(\R^N,\gamma)$ into $L^2(\R^N,\gamma)$ is
compact; see \cite{ChiacchioNeumann}. For unbounded domains, Lipschitz regularity and the
condition $0<\gamma(\Omega)<1$ do not by themselves ensure compactness.
\end{remark}

\subsection{The radial profile of the ball}

Fix $R>0$ and let $\dd\nu(r)=r^{N-1}e^{-r^2/2}\dd r$ on $(0,R)$. Let
$\cH_R$ be the space of functions $f\in H^1_{\mathrm{loc}}((0,R])$ such
that $\int_0^R(f'^2+f^2/r^2)\dd\nu<\infty$, and define
\begin{equation}\label{eq:lambda}
 \lambda=\lambda(N,R)=\min_{f\in\cH_R\setminus\{0\}}
 \frac{\int_0^R\bigl(f'^2+(N-1)f^2/r^2\bigr)\dd\nu}{\int_0^Rf^2\dd\nu}.
\end{equation}
For $f\in\cH_R$ the function $f(|x|)x_1/|x|$ belongs to $H^1(B_R,\gamma)$
and the square of its norm is comparable with
$\int_0^R(f'^2+f^2/r^2+f^2)\dd\nu$, so the minimum in \eqref{eq:lambda}
is attained by the compactness of the embedding
$H^1(B_R,\gamma)\hookrightarrow L^2(B_R,\gamma)$. We shall see in
Lemma~\ref{lem:firstsector} below that $\lambda=\mu_1(B_R)$; see also
\cite{ChiacchioDiBlasio}.

\begin{lemma}\label{lem:ball}
The minimum in \eqref{eq:lambda} is attained by a function $g$, unique up
to a multiplicative constant, which can be normalised so that
$g(r)=r+O(r^3)$ as $r\to0$. Moreover $g\in C^\infty([0,R])$ and:
\begin{enumerate}[label=\textup{(\roman*)},leftmargin=2.4em]
\item $g>0$ on $(0,R]$ and
\begin{equation}\label{eq:ode}
 g''+\Bigl(\frac{N-1}r-r\Bigr)g'+\Bigl(\lambda-\frac{N-1}{r^2}\Bigr)g=0
 \quad\text{on }(0,R),\qquad g'(R)=0 ;
\end{equation}
\item $g'>0$ on $(0,R)$ and $\lambda R^2>N-1$;
\item for $0<r\le R$,
\begin{equation}\label{eq:wident}
 e^{-r^2/2}r^{N-1}\bigl(rg'(r)-g(r)\bigr)
 =-(\lambda-1)\int_0^r s^{N}e^{-s^2/2}g(s)\dd s ;
\end{equation}
consequently $\lambda>1$ and $rg'(r)<g(r)$ on $(0,R]$, that is, $g(r)/r$
is strictly decreasing;
\item the functions $u_i(x)=g(|x|)x_i/|x|$, $i=1,\dots,N$, are
eigenfunctions of \eqref{eq:problem} in $B_R$ with eigenvalue $\lambda$.
\end{enumerate}
\end{lemma}

\begin{proof}
Let $g$ be a minimiser. Since $|g|$ is again a minimiser we may assume
$g\ge0$. The Euler--Lagrange equation of \eqref{eq:lambda} is
\eqref{eq:ode}, the condition $g'(R)=0$ being the natural boundary
condition. The equation has a regular singular point at $r=0$ with
indicial exponents $1$ and $1-N$, and only the solutions behaving like
$r$ have finite energy; they are multiples of
$r\,M\bigl(\tfrac{1-\lambda}2,\tfrac N2+1,\tfrac{r^2}2\bigr)$, where $M$
is Kummer's function. This gives uniqueness, the regularity of $g$ and
the normalisation. If $g(r_1)=0$ for some $r_1\in(0,R]$, then also
$g'(r_1)=0$, because $g\ge0$ if $r_1<R$ and because of the boundary
condition if $r_1=R$, and then $g\equiv0$. This proves (i). Statement
(iv) follows from (i) by separation of variables.

(ii) Put $p(r)=r^{N-1}e^{-r^2/2}$. Equation \eqref{eq:ode} reads
\begin{equation}\label{eq:sl}
 (pg')'=-\Bigl(\lambda-\frac{N-1}{r^2}\Bigr)pg ,
\end{equation}
and $pg'$ vanishes at $r=0$, since $N\ge2$, and at $r=R$. If
$\lambda R^2\le N-1$ the right-hand side of \eqref{eq:sl} would be
positive on $(0,R)$ and $pg'$ would be strictly increasing, which is
impossible. Hence $\lambda R^2>N-1$, and $pg'$ is increasing on
$(0,r_*)$ and decreasing on $(r_*,R)$, with $r_*=\sqrt{(N-1)/\lambda}$.
Since it vanishes at both ends, $pg'>0$ on $(0,R)$.

(iii) Let $w=rg'-g$. By \eqref{eq:ode},
\[
 w'=rg''=-(N-1)\Bigl(g'-\frac gr\Bigr)+r^2g'-\lambda rg
 =-\frac{N-1}r\,w+rw-(\lambda-1)rg ,
\]
where we used $r^2g'=rw+rg$. Therefore
\[
 \bigl(e^{-r^2/2}r^{N-1}w\bigr)'=-(\lambda-1)r^Ne^{-r^2/2}g ,
\]
and \eqref{eq:wident} follows by integration, since $w(r)=O(r^3)$ as
$r\to0$. At $r=R$ the left-hand side of \eqref{eq:wident} equals
$-e^{-R^2/2}R^{N-1}g(R)<0$, while the integral on the right is positive;
hence $\lambda>1$. Then the right-hand side of \eqref{eq:wident} is
negative for every $r\in(0,R]$, that is, $w<0$.
\end{proof}

\begin{lemma}[Identification of the first eigenspace]\label{lem:firstsector}
The number $\lambda$ in \eqref{eq:lambda} equals $\mu_1(B_R)$.
Its eigenspace has dimension $N$ and is spanned by the functions in
Lemma~\ref{lem:ball}(iv).
\end{lemma}

\begin{proof}
By separation of variables, there is an eigenbasis for \eqref{eq:problem} in
$B_R$ consisting of functions of the form $f(|x|)Y_\ell(x/|x|)$, where $Y_\ell$ is a spherical
harmonic of degree $\ell\ge0$, with eigenvalue $\tau_\ell=\ell(\ell+N-2)$ for
the Laplace--Beltrami operator on $\Sph^{N-1}$, and the corresponding
eigenvalues are the critical values of the radial Rayleigh quotient
\[
 Q_\ell(f)=
 \frac{\int_0^R(f'^2+\tau_\ell f^2/r^2)\dd\nu}
      {\int_0^Rf^2\dd\nu}.
\]
For $\ell=1$ this is the quotient in \eqref{eq:lambda}, so
$Q_1(f)\ge\lambda$; for $\ell\ge2$, since $r\le R$,
\[
 Q_\ell(f)\ge\lambda+\frac{\tau_\ell-(N-1)}{R^2}>\lambda.
\]
It remains to exclude a smaller positive radial eigenvalue. Let $h$
be a nonconstant radial eigenfunction with eigenvalue $\eta$. Smoothness
at the origin and the Neumann condition give $h'(0)=h'(R)=0$.
Differentiating its equation shows that $v=h'$ satisfies
\[
 v''+\Bigl(\frac{N-1}{r}-r\Bigr)v'
 +\Bigl(\eta-1-\frac{N-1}{r^2}\Bigr)v=0,
 \qquad v(0)=v(R)=0.
\]
Here $v\not\equiv0$ because $h$ is not constant, $v\in\cH_R$, and
$v(r)=O(r)$ at the origin. Multiplication by $pv$, with
$p=r^{N-1}e^{-r^2/2}$, followed by integration by parts gives
\[
 \eta-1=Q_1(v)\ge\lambda.
\]
Consequently every positive radial eigenvalue exceeds $\lambda$, and
$\lambda=\mu_1(B_R)$. Finally, the minimiser of \eqref{eq:lambda} is
unique up to a constant and the spherical harmonics of degree one form an
$N$-dimensional space, so the eigenspace of $\lambda$ is spanned by the
functions $u_i$.
\end{proof}

\subsection{The functions \texorpdfstring{$B$}{B} and \texorpdfstring{$\Psi$}{Psi}}

We set $c=g(R)^2$ and extend $g$ by a constant:
\[
 G(r)=\begin{cases} g(r), & 0\le r\le R,\\ g(R), & r>R.\end{cases}
\]
Then $G\in C^{1}([0,\infty))$, $G$ is nondecreasing and $G'$ is bounded.
Write the trial field in vector form as
\begin{equation}\label{eq:field}
 F(y)=G(|y|)\frac{y}{|y|}\quad (y\ne0),\qquad F(0)=0.
\end{equation}
The expansion in Lemma~\ref{lem:ball} gives $DF(0)=I$, and $g'(R)=0$ yields a continuous derivative
across $\partial B_R$. Thus $F$ is bounded and $C^1$ with bounded derivative.
For $r>0$ define
\begin{equation}\label{eq:BPsi}
 B(r)=G'(r)^2+(N-1)\frac{G(r)^2}{r^2},
 \qquad
 \Psi(r)=G(r)^2-\frac{B(r)}{\lambda}.
\end{equation}

\begin{lemma}\label{lem:B}
The functions $B$ and $\Psi$ are continuous on $(0,\infty)$ and:
\begin{enumerate}[label=\textup{(\roman*)},leftmargin=2.4em]
\item $B$ is strictly decreasing, $B(0^+)=N$, $B(R)=(N-1)c/R^2$ and
$B(r)\to0$ as $r\to\infty$;
\item $\Psi$ is strictly increasing, $\Psi(0^+)=-N/\lambda$,
$\Psi(R)=c\bigl(1-(N-1)/(\lambda R^2)\bigr)>0$ and $\Psi(r)\to c$ as
$r\to\infty$;
\item $\displaystyle\int_{B_R}B(|x|)\dd\gamma=\lambda\int_{B_R}g(|x|)^2\dd\gamma$,
that is, $\displaystyle\int_{B_R}\Psi(|x|)\dd\gamma=0$.
\end{enumerate}
\end{lemma}

\begin{proof}
For $r\ge R$ we have $B(r)=(N-1)c/r^2$, which is strictly decreasing
because $N\ge2$. For $0<r<R$ we use \eqref{eq:ode}:
\begin{align}
 B'&=2g'g''+2(N-1)\frac{gg'}{r^2}-2(N-1)\frac{g^2}{r^3}\notag\\
 &=-2g'\bigl(\lambda g-rg'\bigr)-\frac{2(N-1)}{r^3}\bigl(rg'-g\bigr)^2 .
 \label{eq:Bprime}
\end{align}
By Lemma~\ref{lem:ball}, $g'>0$ and $\lambda g-rg'>g-rg'>0$ on $(0,R)$,
so $B'<0$. The limits follow from $g(r)=r+O(r^3)$ and $g'(R)=0$, and
$B$ is continuous at $R$. Since $G^2$ is nondecreasing, $\Psi$ is strictly
increasing, and $\Psi(R)>0$ by Lemma~\ref{lem:ball}(ii). Finally, (iii) is
the identity
$\int_0^R\bigl(g'^2+(N-1)g^2/r^2\bigr)\dd\nu=\lambda\int_0^Rg^2\dd\nu$,
which holds because $g$ is a minimiser in \eqref{eq:lambda}.
\end{proof}

The next identity is responsible for the simple form of the second-order
term in \eqref{eq:Eexp}.

\begin{lemma}\label{lem:pohozaev}
We have
\begin{equation}\label{eq:pohozaev}
 \int_{B_R}|x|\,\Psi'(|x|)\dd\gamma=2\int_{B_R}g(|x|)^2\dd\gamma .
\end{equation}
Consequently, if $\varphi=\Psi(R)-\Psi$ on $[0,R]$, then
\begin{equation}\label{eq:phimoment}
 \int_{B_R}\varphi(|x|)\Bigl(1-\frac{|x|^2}{N}\Bigr)\dd\gamma
 =\frac2N\int_{B_R}g(|x|)^2\dd\gamma .
\end{equation}
\end{lemma}

\begin{proof}
Let $u_i(x)=g(|x|)x_i/|x|$. By Lemma~\ref{lem:ball}(iv), $u_i$ is a
Neumann eigenfunction of $B_R$ with eigenvalue $\lambda$, so the weak
formulation of Section~\ref{sec:prelim} holds with the test function
$v_i=x\cdot\nabla u_i$; both functions are smooth on the closed ball. The
pointwise identities
\[
 \nabla u_i\cdot\nabla(x\cdot\nabla u_i)
 =|\nabla u_i|^2+\frac12 x\cdot\nabla(|\nabla u_i|^2),
 \qquad u_i(x\cdot\nabla u_i)=\frac12 x\cdot\nabla(u_i^2)
\]
give, after summing over $i$ and writing $r=|x|$,
\[
 \int_{B_R}\bigl(2B(r)+rB'(r)\bigr)\dd\gamma
 =\lambda\int_{B_R}r(g^2)'(r)\dd\gamma.
\]
Together with Lemma~\ref{lem:B}(iii), this yields
\[
 \int_{B_R}r\Psi'(r)\dd\gamma
 =\frac2\lambda\int_{B_R}B(r)\dd\gamma
 =2\int_{B_R}g(r)^2\dd\gamma.
\]
Finally, $\varphi(R)=0$ and
$\operatorname{div}(xe^{-|x|^2/2})=(N-|x|^2)e^{-|x|^2/2}$ imply
\[
 \int_{B_R}\varphi(r)(N-r^2)\dd\gamma
 =-\int_{B_R}x\cdot\nabla\varphi(r)\dd\gamma
 =\int_{B_R}r\Psi'(r)\dd\gamma.
\]
Dividing by $N$ proves \eqref{eq:phimoment}.
\end{proof}

\section{The Weinberger centre and Anderson's inequality}\label{sec:tools}

\subsection{The Weinberger centre}

The following lemma is a special case of the results of \cite{Laugesen}.
We include the short proof because $\Omega$ may be unbounded, so that the
restriction of $\gamma$ to $\Omega$ need not have compact support.

\begin{lemma}\label{lem:centre}
Let $\Omega\subset\R^N$ be a measurable set with $\gamma(\Omega)>0$. There
is a unique point $x_0\in\R^N$ such that
\begin{equation}\label{eq:centre}
 \int_\Omega G(|x-x_0|)\,\frac{x-x_0}{|x-x_0|}\dd\gamma(x)=0 .
\end{equation}
\end{lemma}

\begin{proof}
Let $\Gamma(r)=\int_0^rG(s)\dd s$ and
\[
 \Phi(\xi)=\int_\Omega\Gamma(|x-\xi|)\dd\gamma(x),\qquad \xi\in\R^N .
\]
Since $0\le\Gamma(r)\le g(R)\,r$, the function $\Phi$ is finite. The map
$\xi\mapsto\Gamma(|x-\xi|)$ is of class $C^1$, with gradient
$-G(|x-\xi|)(x-\xi)/|x-\xi|$, which is continuous because $G(0)=0$, and
bounded by $g(R)$; hence $\Phi\in C^1(\R^N)$ and
\[
 \nabla\Phi(\xi)=-\int_\Omega G(|x-\xi|)\,\frac{x-\xi}{|x-\xi|}\dd\gamma(x).
\]
The function $\Gamma$ is convex and strictly increasing, because
$\Gamma'=G$ is nondecreasing and positive on $(0,\infty)$. For
$\xi_1\ne\xi_2$ and $x$ outside the line through $\xi_1$ and $\xi_2$, the
function $t\mapsto|x-(1-t)\xi_1-t\xi_2|$ is strictly convex, hence so is
its composition with $\Gamma$. Since lines are $\gamma$-negligible, $\Phi$
is strictly convex. Finally $\Gamma(r)\ge g(R)(r-R)$ for all $r\ge0$, so
\[
 \Phi(\xi)\ge g(R)\int_\Omega\bigl(|\xi|-|x|-R\bigr)\dd\gamma(x)
 \longrightarrow+\infty\qquad\text{as }|\xi|\to\infty .
\]
Therefore $\Phi$ has a unique critical point, its minimum point, and
\eqref{eq:centre} is the equation $\nabla\Phi(x_0)=0$.
\end{proof}

\begin{definition}\label{def:centre}
The point $x_0=x_0(\Omega)$ of Lemma~\ref{lem:centre} is called the
\emph{Weinberger centre} of $\Omega$ (relative to the profile $G$, that
is, to the radius $R$).
\end{definition}

\begin{remark}\label{rem:centre}
If $T$ is an orthogonal transformation, then $x_0(T\Omega)=Tx_0(\Omega)$,
by the uniqueness in Lemma~\ref{lem:centre}. In particular $x_0=0$ if
$\Omega=-\Omega$, and more generally if $\Omega$ is invariant under a
group of orthogonal transformations whose only common fixed point is the
origin.
\end{remark}

\subsection{Anderson's inequality and a rearrangement lemma}

Anderson's inequality \cite{Anderson} states that
$\gamma(K+x_0)\le\gamma(K)$ for every convex set $K$ with $K=-K$ and every
$x_0\in\R^N$. For balls the inequality is strict and elementary; we
include the proof for completeness.

\begin{lemma}\label{lem:anderson}
Let $\rho>0$ and $e\in\Sph^{N-1}$. The function
$s\mapsto\gamma(B_\rho(se))$ is strictly decreasing on $[0,\infty)$. In
particular $\gamma(B_\rho(x_0))<\gamma(B_\rho)$ for every $x_0\ne0$.
\end{lemma}

\begin{proof}
Write $\gamma(x)$ also for the density of $\gamma$ and let $e=e_1$. Then
$f(s)=\gamma(B_\rho(se_1))=\int_{B_\rho}\gamma(y+se_1)\dd y$ and, by the
divergence theorem,
\[
 f'(s)=\int_{B_\rho}\partial_{y_1}\bigl[\gamma(y+se_1)\bigr]\dd y
 =\int_{\partial B_\rho\cap\{y_1>0\}}\frac{y_1}{\rho}
 \bigl[\gamma(y+se_1)-\gamma(\hat y+se_1)\bigr]\dd\mathcal H^{N-1}(y),
\]
where $\hat y=y-2y_1e_1$. Since $|y+se_1|^2-|\hat y+se_1|^2=4sy_1>0$ for
$s>0$ and $y_1>0$, the integrand is negative and $f'(s)<0$ for $s>0$.
\end{proof}

\begin{lemma}\label{lem:rearr}
Let $\Omega\subset\R^N$ be measurable with $\gamma(\Omega)=\gamma(B_R)$,
let $x_0\in\R^N$ and let $h\colon(0,\infty)\to[0,\infty)$ be bounded and
nonincreasing. Then
\begin{equation}\label{eq:rearr}
 \int_\Omega h(|x-x_0|)\dd\gamma(x)\ \le\ \int_{B_R}h(|x|)\dd\gamma(x).
\end{equation}
If $h$ is strictly decreasing on $(0,R)$ and equality holds in
\eqref{eq:rearr}, then $x_0=0$ and $\gamma(\Omega\,\triangle\,B_R)=0$.
\end{lemma}

\begin{proof}
For $t>0$ let $\rho(t)=\sup\{r>0:h(r)>t\}\in[0,+\infty]$, with $\rho(t)=0$
if the set is empty. Since $h$ is nonincreasing, the set
$\{x:h(|x-x_0|)>t\}$ is the open or closed ball of radius $\rho(t)$ centred
at $x_0$ (the whole space if $\rho(t)=+\infty$, in which case the two
inequalities below are equalities). By the layer-cake formula and
Lemma~\ref{lem:anderson},
\begin{align*}
 \int_\Omega h(|x-x_0|)\dd\gamma
 &=\int_0^\infty\gamma\bigl(\Omega\cap B_{\rho(t)}(x_0)\bigr)\dd t
 \le\int_0^\infty\min\bigl\{\gamma(B_R),\gamma(B_{\rho(t)}(x_0))\bigr\}\dd t\\
 &\le\int_0^\infty\min\bigl\{\gamma(B_R),\gamma(B_{\rho(t)})\bigr\}\dd t
 =\int_0^\infty\gamma\bigl(B_R\cap B_{\rho(t)}\bigr)\dd t
 =\int_{B_R}h(|x|)\dd\gamma .
\end{align*}
Assume now that $h$ is strictly decreasing on $(0,R)$. For
$t\in(h(R^-),h(0^+))$, one has $0<\rho(t)<R$, so the second inequality
is strict if $x_0\ne0$. Thus equality requires $x_0=0$.
In that case, using equal measures, the integral deficit is
\[
 \int_{B_R\setminus\Omega}\bigl(h(|x|)-h(R^-)\bigr)\dd\gamma
 +\int_{\Omega\setminus B_R}\bigl(h(R^-)-h(|x|)\bigr)\dd\gamma.
\]
Both terms are nonnegative, and the first integrand is strictly positive
inside $B_R$. Equality therefore implies
$\gamma(B_R\setminus\Omega)=0$, and then
$\gamma(\Omega\triangle B_R)=0$.
\end{proof}

\section{The first eigenvalue}\label{sec:first}

\subsection{The inequality and the equality case}

\begin{proof}[Proof of Theorem~\ref{thm:main}]
Let $x_0$ be the Weinberger centre of $\Omega$ and, for $i=1,\dots,N$,
\begin{equation}\label{eq:trial}
 P_i(x)=G(|x-x_0|)\,\frac{x_i-x_{0,i}}{|x-x_0|}.
\end{equation}
The functions $P_i$ are bounded and Lipschitz continuous on $\R^N$, so
they belong to $H^1(\Omega,\gamma)$, and $\int_\Omega P_i\dd\gamma=0$ by
\eqref{eq:centre}. By \eqref{eq:minmax},
$\mu_1(\Omega)\int_\Omega P_i^2\dd\gamma\le\int_\Omega|\nabla
P_i|^2\dd\gamma$ for every $i$. With $r=|x-x_0|$ and $\theta=(x-x_0)/r$ we
have
\begin{equation}\label{eq:gradP}
 \nabla P_i=G'(r)\theta_i\theta+\frac{G(r)}{r}\bigl(e_i-\theta_i\theta\bigr),
\end{equation}
hence $\sum_iP_i^2=G(r)^2$ and $\sum_i|\nabla P_i|^2=B(r)$. Summing over
$i$,
\begin{equation}\label{eq:sum}
 \mu_1(\Omega)\int_\Omega G(|x-x_0|)^2\dd\gamma
 \le\int_\Omega B(|x-x_0|)\dd\gamma .
\end{equation}
By Lemma~\ref{lem:B}, $B$ is nonincreasing and bounded and $c-G^2$ is
nonincreasing, nonnegative and bounded. Lemma~\ref{lem:rearr} gives
\begin{equation}\label{eq:two}
 \int_\Omega B(|x-x_0|)\dd\gamma\le\int_{B_R}B(|x|)\dd\gamma,
 \qquad
 \int_\Omega G(|x-x_0|)^2\dd\gamma\ge\int_{B_R}g(|x|)^2\dd\gamma ,
\end{equation}
the second inequality because
$\int_\Omega(c-G^2)\dd\gamma\le\int_{B_R}(c-g^2)\dd\gamma$ and
$\gamma(\Omega)=\gamma(B_R)$. By \eqref{eq:sum}, \eqref{eq:two} and
Lemma~\ref{lem:B}(iii),
\begin{equation}\label{eq:chain1}
 \mu_1(\Omega)\le\frac{\int_{B_R}B(|x|)\dd\gamma}{\int_{B_R}g(|x|)^2\dd\gamma}
 =\lambda .
\end{equation}
By Lemma~\ref{lem:firstsector}, $\lambda=\mu_1(B_R)$, so
\eqref{eq:chain1} is \eqref{eq:SW}.

If $\mu_1(\Omega)=\lambda$, then \eqref{eq:sum}, \eqref{eq:two} and
Lemma~\ref{lem:B}(iii) form the closed chain
\begin{multline*}
 \lambda\int_\Omega G(|x-x_0|)^2\dd\gamma
 \le\int_\Omega B(|x-x_0|)\dd\gamma
 \le\int_{B_R}B(|x|)\dd\gamma\\
 =\lambda\int_{B_R}g(|x|)^2\dd\gamma
 \le\lambda\int_\Omega G(|x-x_0|)^2\dd\gamma ,
\end{multline*}
so equality holds in the first inequality of \eqref{eq:two}. Since $B$ is
strictly decreasing on $(0,R)$, Lemma~\ref{lem:rearr} gives $x_0=0$ and
$\gamma(\Omega\,\triangle\,B_R)=0$. Then $\Omega\setminus\overline{B_R}$
is an open $\gamma$-null set, hence empty, so the open set $\Omega$ is
contained in $B_R$, and $B_R\setminus\Omega$ is a relatively closed null
set. Since $\Omega$ is a Lipschitz domain, it lies locally on one side of
its boundary, so that every point of $\partial\Omega\cap B_R$ would have
a neighbourhood meeting $B_R\setminus\Omega$ in a set of positive
measure; hence $\partial\Omega\cap B_R=\emptyset$ and $\Omega=B_R$.
Conversely, equality obviously holds for $\Omega=B_R$.
\end{proof}

\begin{remark}[On the Lipschitz assumption]\label{rem:lip}
The regularity of $\partial\Omega$ plays no role in the inequality
\eqref{eq:SW}: the proof uses only the weak formulation of
Section~\ref{sec:prelim}, in which the Neumann condition is the natural
boundary condition, and it applies verbatim to every open connected set
$\Omega$ with $\gamma(\Omega)<1$ and compact embedding
$H^1(\Omega,\gamma)\hookrightarrow L^2(\Omega,\gamma)$. Here equality implies $\gamma(\Omega\triangle B_R)=0$. Removing the origin from $B_R$ leaves its Sobolev space and Neumann spectrum unchanged, since a point has zero $H^1$-capacity in dimensions $N\ge2$ and the Gaussian density on the ball is bounded above and below by positive constants. Thus literal set equality requires some boundary regularity. Conversely, a null modification can lower the first eigenvalue. In dimension two, let $\Omega$ be the disc $B_R$
deprived of a closed radius, so that $0<r<R$ and $0<\theta<2\pi$ are
polar coordinates on $\Omega$. Then $\gamma(\Omega)=\gamma(B_R)$, the
embedding is compact (it suffices to argue on the two half-discs), and the
function $w(r,\theta)=g(r)\cos(\theta/2)$ has mean zero with
\[
 \frac{\int_\Omega|\nabla w|^2\dd\gamma}{\int_\Omega w^2\dd\gamma}
 =\frac{\int_0^R\bigl(g'^2+g^2/(4r^2)\bigr)\,r e^{-r^2/2}\dd r}
       {\int_0^Rg^2\,r e^{-r^2/2}\dd r}<\lambda ,
\]
so that $\mu_1(\Omega)<\mu_1(B_R)$, although $\Omega$ and $B_R$ differ
by a null set. The Lipschitz assumption in the definition of $\cA_N$
rules out this kind of example and makes the equality case clean.
\end{remark}

\subsection{The centre estimate: proof of Theorem~\ref{thm:quant}}

We now define the function $\cE_{N,R}$ of Theorem~\ref{thm:quant}. Let
$\varphi=\Psi(R)-\Psi$ on $[0,R]$; by Lemma~\ref{lem:B}, $\varphi$ is
nonnegative, strictly decreasing and $\varphi(R)=0$. For $a\ge0$ and
$e\in\Sph^{N-1}$ we set
\begin{equation}\label{eq:Edef}
 \cE_{N,R}(a)=\int_{B_R}\varphi(|x|)\dd\gamma(x)
 -\int_{B_R(ae)}\varphi(|x-ae|)\dd\gamma(x).
\end{equation}
By rotation invariance the definition does not depend on $e$.

\begin{lemma}\label{lem:E}
The function $\cE_{N,R}$ has the following properties.
\begin{enumerate}[label=\textup{(\roman*)},leftmargin=2.4em]
\item $\cE_{N,R}(0)=0$, $\cE_{N,R}$ is strictly increasing on $[0,\infty)$
and $\cE_{N,R}(a)\to\Psi(R)\gamma(B_R)$ as $a\to\infty$.
\item For every $a\ge0$,
\begin{equation}\label{eq:Ealt}
 \cE_{N,R}(a)=\int_{B_R(ae)}\Psi(|x-ae|)\dd\gamma(x)
 +\Psi(R)\bigl[\gamma(B_R)-\gamma(B_R(ae))\bigr].
\end{equation}
\item For every $a\ge0$,
\begin{equation}\label{eq:Erep}
 \cE_{N,R}(a)=\int_{B_R}\varphi(|y|)
 \bigl[1-e^{-a^2/2}\cosh(a\,y\cdot e)\bigr]\dd\gamma(y);
\end{equation}
in particular $\cE_{N,R}$ is real-analytic on $[0,\infty)$ and the
expansion \eqref{eq:Eexp} holds.
\end{enumerate}
\end{lemma}

\begin{proof}
(i) The equality $\cE_{N,R}(0)=0$ is immediate from \eqref{eq:Edef}. By
the layer-cake formula,
\[
 \int_{B_R(ae)}\varphi(|x-ae|)\dd\gamma(x)
 =\int_0^{\varphi(0)}\gamma\bigl(B_{\rho(t)}(ae)\bigr)\dd t ,
\]
where $\rho(t)\in(0,R)$ is defined by $\varphi(\rho(t))=t$ for
$0<t<\varphi(0)$. By Lemma~\ref{lem:anderson} the integrand is strictly
decreasing in $a$ for every such $t$; hence $\cE_{N,R}$ is strictly
increasing. Moreover, $\varphi$ is bounded and $\gamma(B_R(ae))\to0$ as
$a\to\infty$, so the integral above tends to zero and
\[
 \lim_{a\to\infty}\cE_{N,R}(a)=\int_{B_R}\varphi(|x|)\dd\gamma
 =\Psi(R)\gamma(B_R),
\]
where the last equality follows from $\varphi=\Psi(R)-\Psi$ and
Lemma~\ref{lem:B}(iii).

(ii) Since $\varphi=\Psi(R)-\Psi$ on $[0,R]$ and
$\int_{B_R}\varphi(|x|)\dd\gamma=\Psi(R)\gamma(B_R)$, the definition
\eqref{eq:Edef} gives
\[
 \cE_{N,R}(a)=\Psi(R)\gamma(B_R)-\Psi(R)\gamma(B_R(ae))
 +\int_{B_R(ae)}\Psi(|x-ae|)\dd\gamma(x),
\]
which is \eqref{eq:Ealt}.

(iii) Since $\gamma(y+ae)=\gamma(y)e^{-ay\cdot e-a^2/2}$, the change of
variable $x=y+ae$ and the symmetry $y\mapsto-y$ give \eqref{eq:Erep}.
The integrand is an entire function of $a$, bounded uniformly for
$|y|\le R$ and $a$ in compact sets, so $\cE_{N,R}$ is real-analytic.
Uniformly for $|y|\le R$ we have
$1-e^{-a^2/2}\cosh(a\,y\cdot e)=\frac{a^2}2\bigl(1-(y\cdot e)^2\bigr)+O(a^4)$,
and $\int_{B_R}\varphi(|y|)(y\cdot e)^2\dd\gamma
=\frac1N\int_{B_R}\varphi(|y|)|y|^2\dd\gamma$. Hence, by
\eqref{eq:phimoment},
\[
 \cE_{N,R}(a)=\frac{a^2}2\int_{B_R}\varphi(|y|)\Bigl(1-\frac{|y|^2}N\Bigr)\dd\gamma
 +O(a^4)=\frac{a^2}{N}\int_{B_R}g(|y|)^2\dd\gamma+O(a^4).\qedhere
\]
\end{proof}

\begin{proof}[Proof of Theorem~\ref{thm:quant}]
Let $a=|x_0|$, $D=B_R(x_0)$ and $r=|x-x_0|$. By Lemma~\ref{lem:B}(ii),
$\Psi(r)\le\Psi(R)$ in $D$ and $\Psi(r)\ge\Psi(R)$ outside $D$. Therefore
\begin{align}
 \int_\Omega\Psi(r)\dd\gamma
 &=\int_D\Psi(r)\dd\gamma-\int_{D\setminus\Omega}\Psi(r)\dd\gamma
 +\int_{\Omega\setminus D}\Psi(r)\dd\gamma\notag\\
 &\ge\int_D\Psi(r)\dd\gamma+\Psi(R)\bigl[\gamma(\Omega\setminus D)
 -\gamma(D\setminus\Omega)\bigr]=\cE_{N,R}(a),\label{eq:PsiOmega}
\end{align}
by \eqref{eq:Ealt}, because
$\gamma(\Omega\setminus D)-\gamma(D\setminus\Omega)=\gamma(B_R)-\gamma(D)$.
By \eqref{eq:sum} and \eqref{eq:BPsi},
\[
 \bigl(\lambda-\mu_1(\Omega)\bigr)\int_\Omega G(r)^2\dd\gamma
 \ \ge\ \int_\Omega\bigl(\lambda G(r)^2-B(r)\bigr)\dd\gamma
 =\lambda\int_\Omega\Psi(r)\dd\gamma\ \ge\ \lambda\,\cE_{N,R}(a).
\]
Since $\int_\Omega G(r)^2\dd\gamma\le c\,\gamma(\Omega)$ and
$\lambda=\mu_1(B_R)$, this is \eqref{eq:quant}. The properties of
$\cE_{N,R}$ are in Lemma~\ref{lem:E}.
\end{proof}

\begin{remark}\label{rem:quant}
The proof gives the slightly stronger bound
\[
 \mu_1(\Omega)\le\mu_1(B_R)\biggl(1-\frac{\cE_{N,R}(|x_0|)}
 {\int_\Omega G(|x-x_0|)^2\dd\gamma}\biggr).
\]
By Lemma~\ref{lem:E}(i), the factor in
\eqref{eq:quant} is larger than $(N-1)/(\lambda R^2)$ for every $a$. Read
in the opposite direction, \eqref{eq:quant} and \eqref{eq:Eexp} say that
if $\mu_1(\Omega)$ is close to $\mu_1(B_R)$, then the Weinberger centre of
$\Omega$ is close to the origin, with
$|x_0|^2\lesssim\mu_1(B_R)-\mu_1(\Omega)$.
\end{remark}

\subsection{From the deficit to geometric stability}\label{subsec:stability}

For $D=B_R(x_0)$ and $r=|x-x_0|$, define the nonnegative remainder
\begin{equation}\label{eq:shapeF}
 \mathcal F(\Omega,x_0)
 =\int_{D\setminus\Omega}\bigl(\Psi(R)-\Psi(r)\bigr)\dd\gamma
 +\int_{\Omega\setminus D}\bigl(\Psi(r)-\Psi(R)\bigr)\dd\gamma.
\end{equation}
The calculation in \eqref{eq:PsiOmega}, before discarding these terms,
is the exact identity
\[
 \int_\Omega\Psi(r)\dd\gamma
 =\cE_{N,R}(|x_0|)+\mathcal F(\Omega,x_0).
\]
Consequently, with $m=\gamma(B_R)$ and $c=g(R)^2$,
\begin{equation}\label{eq:full-deficit}
 \lambda-\mu_1(\Omega)
 \ge\frac{\lambda}{cm}
 \bigl(\cE_{N,R}(|x_0|)+\mathcal F(\Omega,x_0)\bigr).
\end{equation}

The function $\Psi$ is of class $C^1$ on $(0,\infty)$: by
\eqref{eq:Bprime} and $g'(R)=0$, the left derivative of $\Psi$ at $R$ is
$2(N-1)c/(\lambda R^3)$, which is also the value of
$\Psi'(r)=2(N-1)c/(\lambda r^3)$ at $r=R$. Moreover $\Psi'>0$ on
$(0,\infty)$, because $\Psi'=2gg'-B'/\lambda$ on $(0,R)$, where $g'>0$
and $B'<0$ by Lemmas~\ref{lem:ball} and~\ref{lem:B}. We set
\begin{equation}\label{eq:sigmaL}
 \sigma=\min_{[R/2,\,3R/2]}\Psi'>0,\qquad
 L=\max\Bigl\{2(2\pi)^{-N/2}N\omega_N(3R/2)^{N-1},\frac1R\Bigr\},
\end{equation}
where $\omega_N$ is the Euclidean volume of the unit ball.

\begin{lemma}\label{lem:shell}
For every measurable $\Omega\subset\R^N$ and every $x_0\in\R^N$,
\[
 \mathcal F(\Omega,x_0)\ge
 \frac{3\sigma}{8L}\,\gamma\bigl(\Omega\triangle B_R(x_0)\bigr)^2 .
\]
\end{lemma}

\begin{proof}
Monotonicity and the definition of $\sigma$ imply, for all $r\ge0$,
\[
 |\Psi(r)-\Psi(R)|\ge\sigma\min\{|r-R|,R/2\}.
\]
The Gaussian density is at most $(2\pi)^{-N/2}$, so for $0<t\le R/2$
\[
 \gamma\{x:||x-x_0|-R|<t\}
 \le (2\pi)^{-N/2}\omega_N\bigl((R+t)^N-(R-t)^N\bigr)\le Lt.
\]
Let $\Sigma=\Omega\triangle B_R(x_0)$ and $d=\gamma(\Sigma)$. If $d>0$, set $t=d/(2L)$. Then $t\le R/2$ since
$d\le1$ and $L\ge1/R$. For $0<s<t$ the part of $\Sigma$ lying at radial distance greater than $s$ from
$\partial B_R(x_0)$ has mass at least $d-Ls$. Spheres are $\gamma$-null. Integrating in $s$ and
using \eqref{eq:shapeF} gives
\[
 \mathcal F(\Omega,x_0)\ge\sigma\int_0^t(d-Ls)\dd s
 =\frac{3\sigma}{8L}\,d^2 .
\]
The assertion also holds for $d=0$.
\end{proof}

\begin{proof}[Proof of the bound in Theorem~\ref{thm:stability}]
By Lemma~\ref{lem:E}(iii), $a\mapsto\cE_{N,R}(a)$ is continuous on
$[0,\infty)$, so the expansion \eqref{eq:Eexp} and the positivity of
$\cE_{N,R}$ on $(0,\infty)$ imply that
\[
 \eta=\min_{0\le a\le1}\frac{\cE_{N,R}(a)}{a^2}>0,
\]
where the ratio at zero is defined by continuity as
$N^{-1}\int_{B_R}g^2\dd\gamma$. By monotonicity,
$\cE_{N,R}(a)\ge\eta\min\{a^2,1\}$ for every $a\ge0$.

Let
\[
 H=\max\{1,2(2\pi)^{-N/2}\omega_{N-1}R^{N-1}\}.
\]
Slicing two translated balls along their translation direction gives
\[
 |B_R(ae)\triangle B_R|\le2\omega_{N-1}R^{N-1}a.
\]
Indeed, on each line parallel to $e$ the two intervals are translates
by $a$ and their symmetric difference has length at most $2a$; their
common projection is the $(N-1)$-dimensional ball of radius $R$.
Multiplying by the upper bound for the density and also using the
total Gaussian mass gives
\[
 \gamma(B_R(ae)\triangle B_R)\le H\min\{a,1\}.
\]
Set $d=\gamma(\Omega\triangle B_R(x_0))$ and $b=\min\{|x_0|,1\}$. The triangle inequality and weighted Cauchy--Schwarz give
\begin{align*}
 \gamma(\Omega\triangle B_R)^2 &\le(d+Hb)^2\\
 &\le\left(\frac{8L}{3\sigma}+\frac{H^2}{\eta}\right)
       \left(\frac{3\sigma}{8L}d^2+\eta b^2\right).
\end{align*}
The second factor is bounded above by $cm(\lambda-\mu_1(\Omega))/\lambda$, by
\eqref{eq:full-deficit} and Lemma~\ref{lem:shell}. Since $\gamma(\Omega\triangle
B_R)=m\alpha_\gamma(\Omega)$, this proves \eqref{eq:stability} with
\begin{equation}\label{eq:Cstable}
 C_{N,R}=\frac{\lambda m}{c}
 \left(\frac{8L}{3\sigma}+\frac{H^2}{\eta}\right)^{-1}.
\end{equation}
The constant is invariant under rescaling $g$.
\end{proof}

\subsection{Optimality of the quadratic exponent}\label{sec:power}
For a set of mass $m=\gamma(B_R)$ put $\D(\Omega)=\lambda-\mu_1(\Omega)$.
Let $\rho_N$ denote the standard Gaussian density and let
$\dd\gamma_\partial=\rho_N\dd\mathcal H^{N-1}$ on $\partial B_R$. Write $P_\gamma(B_R)=\int_{\partial B_R}\dd\gamma_\partial$.
\begin{proposition}\label{th:power}
For every $N\ge2$ and $R>0$ there is an analytic family of balls $\Omega_t$ of mass $m$ such that, for all sufficiently small $|t|>0$,
\[
  \alpha_\gamma(\Omega_t)=k_{N,R}|t|+O(t^2),\quad k_{N,R}>0,
  \qquad c_1t^2\le\D(\Omega_t)\le c_2t^2
\]
with $c_1,c_2>0$. No exponent $p<2$ can replace $2$ with a positive uniform constant, even when the
competitors are restricted to balls.
\end{proposition}
\begin{proof}
Fix a unit vector $e$ and set $\Omega_t=B_{r(t)}(te)$. The function
$M(t,s)=\int_{B_s}\rho_N(y+te)\dd y$ is analytic near $(0,R)$, by scaling to a fixed ball. It is even in $t$, and $M_s(0,R)=P_\gamma(B_R)>0$. The implicit function theorem supplies a unique even analytic $r(t)$ near zero with $M(t,r(t))=m$. In fact the divergence theorem gives
\[
 M_{tt}(0,R)=\int_{B_R}\partial_{ee}\rho_N\dd y
 =-R\int_{\partial B_R}(e\cdot\nu)^2\dd\gamma_\partial
 =-\frac{R}{N}P_\gamma(B_R).
\]
It follows that $r(t)=R+Rt^2/(2N)+O(t^4)$.

For small $|t|$ the origin is in $\Omega_t$. The radial function of its boundary in direction $\theta$ is
\[
 t(e\cdot\theta)+\sqrt{r(t)^2-t^2[1-(e\cdot\theta)^2]}
 =R+t(e\cdot\theta)+O(t^2)
\]
uniformly on the sphere. Integrating the absolute Gaussian mass between the two radial boundaries and using $||a+b|-|a||\le|b|$ yields
\begin{equation}\label{eq:alpha}
 k_{N,R}=\frac{1}{m}\int_{\partial B_R}|e\cdot\nu|\dd\gamma_\partial>0,
 \qquad \alpha_\gamma(\Omega_t)=k_{N,R}|t|+O(t^2).
\end{equation}

The upper bound on $\D(\Omega_t)$ requires a lower bound on $\mu_1(\Omega_t)$. Put $s_t=r(t)/R$ and
pull the forms on $\Omega_t$ back by $y\mapsto te+s_ty$, $y\in B_R$. Their mass density relative to
$\gamma$ on $B_R$ is
\[
 w_t(y)=s_t^N\exp\{-(|te+s_ty|^2-|y|^2)/2\}.
\]
Multiplication by $w_t^{1/2}$ identifies the pulled-back $L^2$ space unitarily with
$L^2(B_R,\gamma)$. The energy form there has fixed form domain $H^1(B_R,\gamma)$ and is given, for
real functions, by
\[
 a_t(u,v)=s_t^{-2}\int_{B_R}
  \big(\nabla u-\tfrac12u\nabla\log w_t\big)\cdot
  \big(\nabla v-\tfrac12v\nabla\log w_t\big)\dd\gamma .
\]
These forms have real-analytic coefficients uniformly on the closed ball, are uniformly elliptic for
small $|t|$, and have compact resolvent. Rellich's theorem for analytic self-adjoint form families
\cite[Ch.~VII, \S4]{Kato} therefore gives $N$ real-analytic eigenvalue branches through the isolated
eigenvalue $\lambda$. Their first derivatives are the eigenvalues of $a'_0$ restricted to the
$\lambda$-eigenspace with its $L^2(B_R,\gamma)$ inner product. Indeed, differentiating the weak
eigenvalue equation of a normalized analytic branch against another vector in that eigenspace
cancels the terms involving the derivative of the eigenfunction.

Here $s'_0=0$ and $\partial_t\nabla\log w_t|_{t=0}=-e$, so
\[
 a'_0(u,v)=\tfrac12\int_{B_R}(u\,\partial_e v+v\,\partial_e u)\dd\gamma .
\]
Every eigenfunction in the cluster is odd at $t=0$, and its directional derivative is even. Thus the
whole bilinear form vanishes on the eigenspace. All $N$ branches equal $\lambda+O(t^2)$. The
eigenvalue zero is simple and fixed for all $t$. By Lemma~\ref{lem:firstsector} and spectral
continuity, the gaps below and above the cluster persist for small $|t|$. Its least member is
therefore $\mu_1(\Omega_t)$. This proves $\D(\Omega_t)\le c_2t^2$. The bound \eqref{eq:stability}
and \eqref{eq:alpha} give the matching lower estimate. Finally
$\D(\Omega_t)/\alpha_\gamma(\Omega_t)^p\to0$ for every $p<2$.
\end{proof}

\begin{corollary}[The Weinberger centre]\label{cor:centre}
For the family in Proposition~\ref{th:power}, the centre $x_0(\Omega_t)$ from
Definition~\ref{def:centre} satisfies $x_0(\Omega_t)=\kappa t e+o(t)$ with $\kappa>0$. In
particular, no inequality $\D(\Omega)\ge C|x_0(\Omega)|^p$ with $C>0$ and $0<p<2$ can hold uniformly
near $B_R$.
\end{corollary}
\begin{proof}
Write $b(t)$ for the solution of $\int_{\Omega_t}F(x-b(t))\dd\gamma(x)=0$. At $(t,b)=(0,0)$ the
derivative of this equation with respect to $b$ is $-DI$, where rotational invariance gives
\[
 D=\frac1N\int_{B_R}\left(g'+(N-1)g/r\right)\dd\gamma>0.
\]
Since $F$ is $C^1$ with bounded derivative, the equation is $C^1$ after pulling it back to $B_R$.
The derivative with respect to $t$ at fixed $b=0$ is the moving-boundary integral
\[
 \int_{\partial B_R}F(x)(e\cdot\nu)\dd\gamma_\partial
 =\frac{g(R)P_\gamma(B_R)}{N}e.
\]
Hence $b(t)=\kappa t e+o(t)$ with $\kappa=g(R)P_\gamma(B_R)/(ND)>0$. Here the implicit function
theorem applies because $D>0$, and the local solution agrees with the unique centre of
Lemma~\ref{lem:centre}. The assertion on the exponent follows from Proposition~\ref{th:power}.
\end{proof}

\section{The harmonic mean without symmetry}\label{sec:harmonic}
The matrix argument of \cite{HLT,ChiacchioNeumann} uses the vector field $F$ from \eqref{eq:field}.
We first compose $F$ with a Gaussian contraction to impose the $N$ mean-zero conditions. We then
compare the Gram matrices against the centred Gaussian on $B_R$. Throughout this section,
$T_\#\beta$ denotes the image of the measure $\beta$ under $T$. For real symmetric matrices,
$A\preceq B$ (or $B\succeq A$) means that $B-A$ is positive semidefinite, and $A>0$ means that $A$
is positive definite.

\subsection{A Gaussian contraction and simultaneous centring}
Let $\Phi_1$ and $\phi$ be the distribution function and density of the standard normal law on the line. For $a\ge0$, define
\begin{equation}\label{eq:quantile}
 q_a(t)=\Phi_1^{-1}\!\left(\frac{\Phi_1(t)+\Phi_1(t-2a)}{2}\right).
\end{equation}
For $z=ae$, $a>0$, $|e|=1$, write $t=x\cdot e$ and $x_\perp=x-te$. Define
\[
 T_z(x)=q_a(t)e+x_\perp,\qquad T_0(x)=x,\qquad S_z(x)=2z-x.
\]

\begin{lemma}\label{lem:contraction}
For each fixed $z$ the map $T_z$ is a smooth $1$-Lipschitz diffeomorphism of $\R^N$ satisfying
$T_z(S_zx)=-T_z(x)$. For $a>0$ one has $0<q_a'(t)<1$ at every finite $t$. If $\beta$ is a measure
with $0\le\beta\le\gamma$, then the even part of its image satisfies
\begin{equation}\label{eq:domination}
 \nu_z:=\tfrac12\big((T_z)_\#\beta+(-T_z)_\#\beta\big)\ \le\ \gamma ,
 \qquad \nu_z(\R^N)=\beta(\R^N).
\end{equation}
\end{lemma}
\begin{proof}
Set $J(p)=\phi(\Phi_1^{-1}(p))$ for $0<p<1$. Then $J'(p)=-\Phi_1^{-1}(p)$ and $J''(p)=-1/J(p)<0$.
With $p=\Phi_1(t)$ and $u=\Phi_1(t-2a)$, differentiation of \eqref{eq:quantile} gives
\[
 q_a'(t)=\frac{J(p)+J(u)}{2J((p+u)/2)}\le1.
\]
The derivative is positive and the upper inequality is strict for $a>0$. The endpoint limits of
$q_a$ are $\pm\infty$, and $q_a(2a-t)=-q_a(t)$ by the symmetry of $\Phi_1$. These facts yield the
assertions about $T_z$.

The full measure $(\gamma+(S_z)_\#\gamma)/2$ is the product of a standard Gaussian on $e^\perp$ and
the equally weighted mixture of the one-dimensional normals with means $0,2a$ and variance one. The
distribution function of that mixture is exactly $\Phi_1(q_a(t))$. Consequently
\[
 (T_z)_\#\big((\gamma+(S_z)_\#\gamma)/2\big)=\gamma.
\]
Since $-T_z=T_z\circ S_z$, positivity and $\beta\le\gamma$ give \eqref{eq:domination}. Mass is
preserved. The case $z=0$ follows directly from reflection invariance of $\gamma$.
\end{proof}

\begin{remark}[Contractions and symmetrisation]\label{rem:caffarelli}
By the contraction theorem of Caffarelli \cite{Caffarelli}, see also \cite{KimMilman}, a
probability measure which is more log-concave than $\gamma$ is the image of $\gamma$ under a
$1$-Lipschitz map. Lemma~\ref{lem:contraction} goes in the opposite direction. Indeed,
\[
 \tfrac12\big(\phi(t)+\phi(t-2a)\big)=e^{-a^2/2}\cosh\big(a(t-a)\big)\,\phi(t-a),
\]
so the mixture is a unit Gaussian multiplied by a log-convex factor, and the monotone map
$q_a$ which carries it onto the standard Gaussian is a contraction. The proof given above is
elementary and uses only the concavity of the Gaussian isoperimetric profile $J$. The new point
is the use of this map as a symmetrisation: since $T_z\circ S_z=-T_z$, the reflection about $z$
is turned into the reflection about the origin, and an arbitrary domain is carried to an even
measure dominated by $\gamma$, at no cost in energy because $T_z$ is $1$-Lipschitz. In this way a
transport map takes over the role which translations play in Weinberger's argument and which is
not available for a weighted measure.
\end{remark}

\begin{lemma}\label{lem:quantilecentre}
For $\beta=\mathbf1_\Omega\gamma$ there is $z\in\R^N$ such that
\begin{equation}\label{eq:mean}
 \int F(T_z(x))\dd\beta(x)=0.
\end{equation}
\end{lemma}
\begin{proof}
Denote the integral by $V(z)$. It is continuous by dominated convergence. At $z=0$ continuity also
follows from $t-2a\le q_a(t)\le t$, which implies $|T_z(x)-x|\le2|z|$. On a sufficiently large
sphere $V(ae)\cdot e<0$ for every $e$. To see this, suppose there are $a_j\to\infty$ and unit
vectors $e_j\to e$ with $V(a_je_j)\cdot e_j\ge0$ (pass to a subsequence for the directions). For
every fixed $x$, letting $t=x\cdot e$, one has
\[
 q_{a_j}(x\cdot e_j)\longrightarrow q_\infty(t)=\Phi_1^{-1}(\Phi_1(t)/2)<0 .
\]
Hence $T_{a_je_j}(x)\to y=x-(x\cdot e)e+q_\infty(t)e$, and $F(y)\cdot e<0$ since $y\cdot e<0$.
Dominated convergence against $\beta$, which has positive mass, gives a strictly negative limit, a
contradiction. Choose a large radius $L_0$ with this inward sign. If $V$ had no zero on the closed
ball of radius $L_0$, the continuous self-map $z\mapsto L_0 V(z)/|V(z)|$ would have a Brouwer fixed
point. At such a point $|z|=L_0$ and $V(z)\cdot z>0$. This contradicts the inward sign and proves
\eqref{eq:mean}.
\end{proof}

\subsection{The two Gram matrices}
Write $d=c/R^2$, $A=N^{-1}\int_{B_R}g(|y|)^2\dd\gamma(y)$ and let $I$ be the identity matrix.
Rotational invariance and Lemma~\ref{lem:ball}(iv) give
\begin{equation}\label{eq:energyball}
 \int_{B_R}FF^T\dd\gamma=A I,\qquad
 \int_{B_R}DF\,DF^T\dd\gamma=\lambda A I .
\end{equation}
Indeed, the $(i,j)$ entry of the second matrix is the Dirichlet form applied to $F_i,F_j$ and equals
$\lambda\int_{B_R}F_iF_j\dd\gamma$. The $i$-th row of each Jacobian is the gradient of its $i$-th
component, written as a row vector.
Let $\beta=\mathbf1_\Omega\gamma$. Choose $z$ as in Lemma~\ref{lem:quantilecentre} and write
$U=F\circ T_z$, $\nu=\nu_z$. Define the mass and energy matrices by
\[
 M=\int UU^T\dd\beta,\qquad K=\int DU\,DU^T\dd\beta.
\]
Both are positive definite. Indeed, $T_z(\Omega)$ is open and $v\cdot F$ vanishes only on the
hyperplane $v^\perp$ when $v\ne0$, so no nonzero linear combination of components of $U$ is zero in
$L^2(\beta)$. A linear combination with zero gradient would be constant on the connected domain and
would have mean zero by \eqref{eq:mean}. The trial functions are bounded and Lipschitz and thus
belong to $H^1(\Omega,\gamma)$.

The compression to their span, inside the mean-zero subspace, has generalized eigenvalues
$\Lambda_j$ of $(K,M)$ in increasing order. The min--max principle gives $\mu_j(\Omega)\le\Lambda_j$
for $1\le j\le N$. Therefore
\begin{equation}\label{eq:ritz}
 \sum_{j=1}^N\mu_j(\Omega)^{-1}\ge\sum_{j=1}^N\Lambda_j^{-1}
 =\tr(M^{1/2}K^{-1}M^{1/2})=\tr(K^{-1}M).
\end{equation}
Set $C(y)=DF(y)DF(y)^T$. As $F$ is odd, $FF^T$ and $C$ are even. For each even bounded matrix field
$\Xi$ one has $\int\Xi(T_z(x))\dd\beta(x)=\int\Xi(y)\dd\nu(y)$, entry by entry. To apply this to the
energy, first use the chain rule and the contraction in Lemma~\ref{lem:contraction}. For $y=T_z(x)$
this gives
\[
 DU(x)DU(x)^T
 =DF(y)DT_z(x)DT_z(x)^TDF(y)^T\preceq C(y).
\]
Integration therefore yields
\begin{equation}\label{eq:evenmat}
 M=\int FF^T\dd\nu,\qquad K\preceq\int C\dd\nu.
\end{equation}

For $y\ne0$, put $P=yy^T/|y|^2$, $h(r)=G(r)^2/r^2$. The value of $P$ at zero is immaterial as
$\nu\le\gamma$. The radial and tangential derivative formulae yield
\[
 FF^T=G^2P,\qquad C=G'^2P+h(I-P).
\]
Set $Y=\int P\dd\nu$ and $Z=Y-(m/N)I$. Since $\tr P=1$ almost everywhere and $\nu(\R^N)=m$, $Z$ is
symmetric with $\tr Z=0$. We claim that
\begin{equation}\label{eq:pair}
 M\succeq A I+cZ,\qquad K\preceq \lambda A I-dZ=:W.
\end{equation}
In fact $c-G^2$ is nonnegative and supported in $\overline{B_R}$, so
\[
 M=cY-\int_{B_R}(c-g^2)P\dd\nu
 \succeq cY-\int_{B_R}(c-g^2)P\dd\gamma=A I+cZ
\]
by rotational invariance. To bound the energy, use $h\ge d$ inside $B_R$, $h\le d$ outside, and $G'=0$ outside. Thus
\[
 C\preceq d(I-P)+\mathbf1_{B_R}\{G'^2P+(h-d)(I-P)\}.
\]
The matrix in braces is positive semidefinite inside $B_R$. For each vector $v$, its quadratic form
at $v$ is nonnegative, so replacing $\nu$ by $\gamma$ on $B_R$ gives an upper bound in the same
matrix order. Using \eqref{eq:energyball} gives
\[
 K\preceq d(mI-Y)+\int_{B_R}[C-d(I-P)]\dd\gamma=\lambda A I-dZ.
\]
This proves \eqref{eq:pair}. The comparison uses only domination as measures and the fixed total
mass. No radiality of $\nu$ is required.

\subsection{The trace inequality and its equality case}
\begin{proof}[Proof of Theorem~\ref{th:hm}]
Since $0<K\preceq W$ and $M>0$, inversion of the positive matrices followed by the mass bound yields
\[
 \tr(K^{-1}M)\ge\tr(W^{-1}M)
 \ge\tr\big(W^{-1}(A I+cZ)\big).
\]
Indeed, if $P_0,Q_0\succeq0$, then $\tr(P_0Q_0)=\tr(Q_0^{1/2}P_0Q_0^{1/2})\ge0$, with strict
inequality if $Q_0>0$ and $P_0\ne0$. Apply this first to $K^{-1}-W^{-1}$ and $M$, then to $M-(A
I+cZ)$ and $W^{-1}$. These two steps require no positivity of $A I+cZ$. Let $s_i$ be the eigenvalues
of $Z$. All $\lambda A-ds_i$ are positive. On $s<\lambda A/d$ the function
\[
 f(s)=\frac{A+cs}{\lambda A-ds},\qquad
 f''(s)=\frac{2dA(c\lambda+d)}{(\lambda A-ds)^3}
\]
is strictly convex. Since $\sum_i s_i=0$, Jensen's inequality gives $\sum_i f(s_i)\ge N
f(0)=N/\lambda$. Combining this with \eqref{eq:ritz} proves \eqref{eq:hm}.

For equality, first suppose $z=ae\ne0$. At each $x$ with $y=T_z(x)$,
\[
 C(y)-DU(x)DU(x)^T
 =(1-q_a'(x\cdot e)^2)\,DF(y)e\,[DF(y)e]^T.
\]
The coefficient is strictly positive. For $x$ off the line $\R e$, the vector $y$ is off that line
as well and the tangential component of $DF(y)e$ is $(G(|y|)/|y|)(I-P)e\ne0$. The line is null since
$N\ge2$. The integrated difference is positive semidefinite with positive trace. Hence $W-K$ is a
nonzero positive semidefinite matrix, as is $K^{-1}-W^{-1}$. Since $M>0$, the first trace comparison
is strict.

It remains to consider $z=0$. Equality implies $M=A I+cZ$ since $W^{-1}>0$. Taking the trace of the mass error gives
\[
 0=\int_{B_R}(c-g^2)\dd(\gamma-\nu).
\]
The measure is nonnegative and the factor is positive at every interior point, so
$\nu(B_R)=\gamma(B_R)=m$. As $T_0(x)=x$ and $B_R=-B_R$, $\nu(B_R)=\gamma(\Omega\cap B_R)$. Therefore
$\gamma(\Omega\triangle B_R)=0$. The Lipschitz argument in the proof of Theorem~\ref{thm:main} now
gives $\Omega=B_R$. Conversely, Lemma~\ref{lem:firstsector} gives
$\mu_1(B_R)=\cdots=\mu_N(B_R)=\lambda$, so $B_R$ attains equality.
\end{proof}

\section{Sharp stability of the harmonic mean}\label{sec:hmstability}

Let $m=\gamma(B_R)$ and $\lambda=\mu_1(B_R)$. Use the reciprocal-sum deficit
\[
 D_{\rm rec}=\sum_{j=1}^N\mu_j(\Omega)^{-1}-N/\lambda
\]
and the notation $F,T_z,\beta,\nu,M,K,W,A,c,d$ of Section~\ref{sec:harmonic}.
Here $z$ is any parameter satisfying \eqref{eq:mean}; write $a=|z|$,
$b=\min\{a,1\}$ and $\delta=\nu(B_R^c)$. The strategy of retaining the
energy remainder is related to the Euclidean reciprocal-sum stability
argument of Li and Wang \cite{LiWang}. In the Gaussian problem, translating
a ball changes its measure. The contraction contributes a second remainder
which controls the displacement from the fixed origin.

\subsection{From the reciprocal sum to an energy remainder}

\begin{lemma}\label{lem:hmcoerc}
There is $k_0=k_0(N,R)>0$ such that
\[
 D_{\rm rec}\ge k_0\tr(W-K).
\]
\end{lemma}
\begin{proof}
First, $M\succeq s_0 I$ uniformly in $\Omega$ and $z$. In fact, for a unit vector
$v$ the zero set of $v\cdot F(y)$ is a hyperplane. By rotation invariance,
there is a single $\varepsilon>0$ such that
$\gamma\{|v\cdot F|\le\varepsilon\}\le m/2$ for all unit $v$.
As $\nu\le\gamma$ and $\nu(\R^N)=m$, at least $m/2$ of the $\nu$-mass
lies outside that set. Thus $s_0=m\varepsilon^2/2$ works by \eqref{eq:evenmat}.
Also $0<K\preceq W\preceq w I$ with $w=\lambda A+dm/N$, since
$Z=Y-(m/N)I$ and $Y\succeq0$.

The trace comparison in the proof of Theorem~\ref{th:hm} gives
$\tr(W^{-1}M)\ge N/\lambda$. Subtract this baseline using \eqref{eq:ritz}:
\[
 D_{\rm rec}\ge \tr\big[(K^{-1}-W^{-1})M\big]
 \ge s_0\tr(K^{-1}-W^{-1}).
\]
If $X=W^{-1/2}KW^{-1/2}$ then $0<X\preceq I$. Applying
$x^{-1}-1\ge1-x$ on $(0,1]$ to $X$ gives
\[
 K^{-1}-W^{-1}\succeq W^{-1}(W-K)W^{-1}.
\]
Cyclicity of the trace, $W^{-2}\succeq w^{-2}I$, and $W-K\succeq0$ yield the
claim with $k_0=s_0/w^2$.
\end{proof}

\subsection{Exterior mass and displacement of the centre}

\begin{lemma}\label{lem:hmremainders}
There are positive constants $k_1,k_2$, depending only on $N,R$, such that
\begin{equation}\label{eq:twogaps}
 \tr(W-K)\ge k_1\delta^2+k_2 b^2 .
\end{equation}
\end{lemma}
\begin{proof}
Put $C(y)=DF(y)DF(y)^T$ and $h(r)=G(r)^2/r^2$. Decompose
\[
 W-K=\left(W-\int C\dd\nu\right)+\left(\int C\dd\nu-K\right).
\]
Both differences are positive semidefinite by \eqref{eq:evenmat} and the
proof of \eqref{eq:pair}. The first one is exactly
\begin{align*}
 W-\int C\dd\nu
 &=\int_{B_R}[C-d(I-P)]\dd(\gamma-\nu)
   +\int_{B_R^c}(d-h)(I-P)\dd\nu .
\end{align*}
The interior integrand is positive semidefinite. Since $\tr(I-P)=N-1$, the
exterior contribution to the trace is $(N-1)\int_{B_R^c}(d-h)\dd\nu$.
For $r\ge R$, $d-h(r)=c/R^2-c/r^2$, hence
\[
 d-h(r)\ge\frac{2c}{(R+1)^3}\min\{r-R,1\}.
\]
Set $L_* =\max\{1,\sup_{s>0}\frac{\mathrm d}{\mathrm ds}\gamma(B_s)\}$, which
is finite by the Gaussian radial density formula. For $0\le u\le1$,
$\nu\{R<|y|\le R+u\}\le L_*u$. Integrating the resulting tail bound up to
$\delta/L_*\le1$ gives
\[
 \int_{B_R^c}\min\{|y|-R,1\}\dd\nu
 \ge \int_0^{\delta/L_*}(\delta-L_*u)\dd u
 =\frac{\delta^2}{2L_*}.
\]
Thus the first trace is at least $k_1\delta^2$, with
$k_1=(N-1)c/[L_*(R+1)^3]$.

For the second trace, suppose $a>0$ and write $z=ae$. The exact identity
from the equality proof of Theorem~\ref{th:hm} gives
\begin{equation}\label{eq:axialloss}
 \tr\!\left(\int C\dd\nu-K\right)
 =\int_\Omega(1-q_a'(x\cdot e)^2)\,|DF(T_z(x))e|^2\dd\gamma(x).
\end{equation}
We bound both factors from below on a set carrying a fixed portion of the
mass of $\Omega$. Choose $D_0>0$ so that $\gamma(B_{D_0}^c)\le m/4$.
Since $N\ge2$, a line has Gaussian measure zero. By rotation invariance,
one can choose $u_0>0$ such that
$\gamma\{x:|x-(x\cdot e)e|<u_0\}\le m/4$ for every unit $e$.
The set
\[
 E_e=\{x:|x|\le D_0,\ |x-(x\cdot e)e|\ge u_0\}
\]
then satisfies $\gamma(\Omega\cap E_e)\ge m/2$.

Let $J(p)=\phi(\Phi_1^{-1}(p))$ as in Lemma~\ref{lem:contraction}.
Since $J''=-1/J\le-\sqrt{2\pi}$, its midpoint Jensen gap for $p,v\in(0,1)$
is at least $\sqrt{2\pi}(p-v)^2/8$. Apply this with
$p=\Phi_1(t)$ and $v=\Phi_1(t-2a)$ (the number denoted by $u$ in the proof of
Lemma~\ref{lem:contraction}). Using the formula for $q_a'$ and
$J\le(2\pi)^{-1/2}$ gives
\[
 1-q_a'(t)^2\ge1-q_a'(t)\ge\frac{\pi}{4}
        \bigl(\Phi_1(t)-\Phi_1(t-2a)\bigr)^2 .
\]
When $|t|\le D_0$, the interval $[t-2b,t]$ is contained in $[t-2a,t]$
and in $[-D_0-2,D_0]$. Consequently the last expression is at least
$\pi\phi(D_0+2)^2 b^2$.

For the other factor, the definition of $q_a$ gives
$\Phi_1^{-1}(\Phi_1(t)/2)\le q_a(t)\le t$. In particular, if $|x|\le D_0$
then $|T_z(x)|\le D_1$ with $D_1$ finite and independent of $a,e$.
For example one may take
\[
 D_1=D_0+\max\{D_0,|\Phi_1^{-1}(\Phi_1(-D_0)/2)|\}.
\]
Set $\ell=\min_{0\le r\le D_1}G(r)/r>0$, using $g'(0)$ at the origin.
For $x\in E_e$ and $y=T_z(x)$, the component of $y$ perpendicular to $e$
has length at least $u_0$. With $P=yy^T/|y|^2$ we have
$|(I-P)e|\ge u_0/D_1$. The tangential part of $DF(y)e$ therefore gives
\[
 |DF(y)e|\ge (G(|y|)/|y|)\,|(I-P)e|\ge\ell u_0/D_1.
\]
Restricting \eqref{eq:axialloss} to $\Omega\cap E_e$ gives $k_2 b^2$ with
$k_2=(m/2)\pi\phi(D_0+2)^2(\ell u_0/D_1)^2>0$. For $a=0$ the asserted
second lower bound is zero. Adding the two traces proves \eqref{eq:twogaps}.
\end{proof}

\subsection{Return to the centred ball and sharpness}

\begin{proof}[Proof of Theorem~\ref{th:hmstability}]
Because $B_R^c$ is invariant under reflection in the origin, the definition
of $\nu$ gives
\[
 \delta=\gamma\{x\in\Omega:T_z(x)\notin B_R\}.
\]
When $a\le1$, $|T_z(x)-x|\le2a$. Thus every point of $\Omega\setminus B_R$
whose image lies in $B_R$ belongs to the exterior shell
$R\le |x|\le R+2a$, of Gaussian mass at most $2L_*a$.
For $a\ge1$, use $\gamma(\Omega\setminus B_R)\le1\le2L_*$. In either case,
since $\gamma(\Omega)=\gamma(B_R)$,
\begin{equation}\label{eq:returnball}
 \frac{m}{2}\alpha_\gamma(\Omega)=\gamma(\Omega\setminus B_R)
 \le\delta+2L_* b .
\end{equation}
By Lemmas~\ref{lem:hmcoerc} and~\ref{lem:hmremainders}, weighted
Cauchy--Schwarz in \eqref{eq:returnball} yields
\begin{equation}\label{eq:recstable}
 D_{\rm rec}\ge C_{\rm rec}\,\alpha_\gamma(\Omega)^2,\qquad
 C_{\rm rec}=\frac{k_0 m^2}{4}
 \left(\frac1{k_1}+\frac{4L_*^2}{k_2}\right)^{-1}>0.
\end{equation}
Writing $H_N$ for the harmonic mean, we have
\[
 \lambda-H_N(\Omega)=\frac{\lambda^2 D_{\rm rec}}{N+\lambda D_{\rm rec}}.
\]
The right-hand side increases with $D_{\rm rec}$. Inserting \eqref{eq:recstable}
and using $\alpha_\gamma\le2$ proves \eqref{eq:hmstability} with
\begin{equation}\label{eq:hmconstant}
 C^{\rm hm}_{N,R}=\frac{\lambda^2 C_{\rm rec}}{N+4\lambda C_{\rm rec}} .
\end{equation}

Finally take the mass-preserving translated balls $\Omega_t$ of
Proposition~\ref{th:power}. Since the harmonic mean of positive numbers
is at least their minimum, Theorem~\ref{th:hm} gives
\[
 0\le\lambda-H_N(\Omega_t)\le\lambda-\mu_1(\Omega_t)=O(t^2).
\]
By \eqref{eq:alpha}, $\alpha_\gamma(\Omega_t)=k_{N,R}|t|+O(t^2)$
with $k_{N,R}>0$. The ratio of the harmonic-mean deficit to
$\alpha_\gamma(\Omega_t)^p$ thus tends to zero for every $0<p<2$.
Moreover $H_N(\Omega_t)\to\lambda$ and
$D_{\rm rec}=N(\lambda-H_N)/(\lambda H_N)$, so the same upper bound and
sharpness hold for the reciprocal sum. Together with the proved lower
bounds this gives exact quadratic order for both deficits along this family.
\end{proof}

\noindent\textbf{AI Usage Declaration.} The author conceived and developed all the results and
proofs in this paper. Claude (Anthropic) was used as an AI assistant to discuss proof strategies,
assist in checking technical steps and help draft the text. The author retains full
responsibility for the correctness and content of the final manuscript.

\end{document}